\documentclass[preprint,12pt]{elsarticle}
\journal{Discrete Applied Mathematics}
\biboptions{numbers,sort&compress}

\usepackage{amsmath,amssymb,amsthm,mathtools}
\usepackage{booktabs,longtable,array,float,listings,placeins}
\usepackage{algorithm}
\usepackage[noend]{algpseudocode}
\algrenewcommand\algorithmicrequire{\textbf{Input:}}
\algrenewcommand\algorithmicensure{\textbf{Output:}}
\algrenewcommand\algorithmicindent{1.2em}
\usepackage{enumitem}
\usepackage{microtype}
\usepackage[T1]{fontenc}
\usepackage{textcomp}
\usepackage{newtxtext,newtxmath}
\usepackage{hyperref}
\hypersetup{colorlinks=true,linkcolor=black,citecolor=black,urlcolor=blue,pdftitle={On the Diameter of Cayley Graphs Generated by Transpositions of Complete Multipartite Graphs},pdfauthor={Xinlu Jiang; Yong-De Feng}}
\allowdisplaybreaks
\setlist{nosep}

\newtheorem{theorem}{Theorem}[section]
\newtheorem{lemma}[theorem]{Lemma}
\newtheorem{corollary}[theorem]{Corollary}

\newtheorem{remark}[theorem]{Remark}

\DeclareMathOperator{\supp}{supp}
\DeclareMathOperator{\Cay}{Cay}
\DeclareMathOperator{\diam}{diam}
\newcommand{\CS}{\mathrm{CS}}
\begin{document}
\begin{frontmatter}
\title{On the Diameter of Cayley Graphs Generated by Transpositions of Complete Multipartite Graphs}
\author[aff1]{Xinlu Jiang}
\author[aff1]{Yong-De Feng\corref{cor1}}
\ead{ydfengxj@163.com}
\cortext[cor1]{Corresponding author.}
\address[aff1]{College of Mathematics and Systems Science, Xinjiang University, Urumqi 830017, Xinjiang, China}

\begin{abstract}
Let $\Gamma=K_{a_1,\ldots,a_k}$ be a complete multipartite graph with $k\geq2$, positive part sizes $a_i$, and $n=\sum_{i=1}^k a_i$. Let $S_\Gamma$ be the set of transpositions corresponding to the edges of $\Gamma$. We derive an exact formula for the word length of every permutation in $\mathfrak{S}_n$ by classifying cycles according to whether their supports lie in a single part and by pairing such cycles across distinct parts. As a consequence, we obtain
\[
\diam\bigl(\Cay(\mathfrak{S}_n,S_\Gamma)\bigr)
=n-1+\left\lfloor\frac{A}{2}\right\rfloor+\varepsilon(\mathbf a),
\]
where $A=\max_{1\leq i\leq k}a_i$ and $\varepsilon(\mathbf a)=1$ if $k$ is odd and every $a_i\in\{2,3\}$, and $0$ otherwise. This formula covers complete bipartite, balanced complete multipartite, and complete split generating graphs. We also give an $O(n)$-time, $O(n)$-space algorithm that constructs a shortest sequence of admissible transpositions. An exhaustive breadth-first search verifies the diameter formula for all 58 part-size types of orders 2 through 8. The MATLAB verification code is included in Appendix A.
\end{abstract}
\end{frontmatter}

\section{Introduction}
Cayley graphs on the symmetric group generated by transpositions provide natural group-theoretic models of interconnection networks and token-routing systems \cite{Akers1989,Heydemann1997}. The distance between two permutations is the minimum number of generator operations required to transform one into the other, and the diameter measures the maximum such distance. Even and Goldreich proved NP-hardness for the minimum-length generator-sequence problem \cite{Even1981}, while Jerrum established PSPACE-completeness for the general problem of finding a shortest expression for a target permutation from an input generating set \cite{Jerrum1985}. When the generators are restricted to edge transpositions, token swapping is also computationally hard \cite{Miltzow2016,Bonnet2018}. Diameter questions for the symmetric and permutation groups have been studied for random generating sets and for general generating sets \cite{BabaiHetyei1992,BabaiSeress1988,BabaiSeress1992,Helfgott2014,Bamberg2014}. The complete-graph case is immediate, while path and star transposition trees yield the bubble-sort and star graphs, whose exact diameters are known; for general transposition trees, upper bounds and estimation algorithms have been developed \cite{Akers1989,Ganesan2012,Kraft2015}.

In this paper, we consider the complete multipartite transposition generating graph $T(S)=\Gamma=K_{a_1,\ldots,a_k}$, where $k\geq2$, $a_i\geq1$, and $n=\sum_{i=1}^k a_i$. Cesi \cite{Cesi2010} studied the spectrum of the corresponding Cayley graphs. Here, we determine their exact word lengths and diameters. The class includes complete bipartite graphs $K_{p,q}$, balanced complete multipartite graphs $K_{\underbrace{q,\ldots,q}_{p\text{ copies}}}$, and complete split graphs $\CS(p,q)=K_p\vee\overline{K_q}$, including the complete-graph boundary case when $q=0$ (the one-vertex case is immediate). The word length also equals the minimum number of legal token swaps needed to reduce the corresponding configuration to the identity. Yamanaka et al. gave an exact polynomial-time solution for complete bipartite graphs \cite{Yamanaka2015}, while Yasui et al. reported an exact formula for complete split graphs in an IPSJ technical report \cite{Yasui2015}. In particular, the bipartite word-length formula below is the specialization of Lemma~5 of Yamanaka et al.~\cite{Yamanaka2015} to two parts. Wagner et al. subsequently used the complete-split optimum reported by Yasui et al.~\cite{Yasui2015} as a lower bound in a qubit-routing framework; see their Lemma~4.6 of \cite{Wagner2023}. Complete multipartite graphs are cographs, and Tonetti, dos Santos, and Urrutia \cite{Tonetti2024} recently solved token swapping on cographs in polynomial time. As explained in Remark~\ref{rem:cographs}, our word-length formula is also a consequence of their Theorem~4.13; the new elements here are the explicit closed form of the pairing term, the exact diameter, and the linear-time construction. Our aim is to treat arbitrary part sizes and numbers of parts within a single framework, including the parity obstruction that arises when more than two parts are present.

Our approach distinguishes cycles supported in a single part from those meeting distinct parts. By pairing cycles of the former type across different parts, we establish a unified exact word-length formula for arbitrary permutations. Both the word length and a shortest generator sequence can be computed in $O(n)$ time by a contiguous-block pairing construction and a cycle-reduction procedure with constant amortized work per deleted vertex. Maximizing the formula gives the exact diameter for arbitrary part sizes, including the exceptional case of an odd number of parts each of size two or three. An exhaustive breadth-first search (BFS) check for small instances independently compares the computed Cayley-graph diameters with the diameter formula. The appendix provides MATLAB code for reproducing these finite diameter checks.

We adopt standard graph-theoretic and permutation-group notation from \cite{Diestel2005,Hungerford1974}. Section~\ref{sec:prelim} introduces the cycle notation, the complete multipartite generating graph, and the maximum cross-part pairing lemma. Section~\ref{sec:word} proves the exact word-length formula. Section~\ref{sec:algorithm} gives a linear-time construction of a shortest generator sequence and analyzes its complexity. Section~\ref{sec:diameter} determines the diameter and derives the three classical special cases. Section~\ref{sec:conclusion} contains concluding remarks. Appendix~\ref{app:matlab} provides MATLAB code for independently checking the diameter formula by exhaustive BFS.

\section{Preliminaries and cycle classification}\label{sec:prelim}
A transposition $(st)$ interchanges $s$ and $t$ and fixes all other elements, where $1\leq s<t\leq n$. Every permutation admits a decomposition into disjoint cycles, unique up to the order of the cycles and cyclic rotation within each cycle. Cycles of length one are fixed points, and cycles of length at least two are nontrivial cycles. Let $c(\pi)$ be the total number of cycles of $\pi$, including fixed points. We use the convention $(\sigma\tau)(x)=\sigma(\tau(x))$.

For any permutation $\pi\in\mathfrak{S}_n$, its support is the set of elements moved by $\pi$, that is,
\[
\supp(\pi)=\{v\in[n]:\pi(v)\ne v\}.
\]
For a nontrivial cycle $Q=(x_1\ \cdots\ x_s)$, we have $\supp(Q)=\{x_1,\ldots,x_s\}$ and $|Q|=|\supp(Q)|=s$.
Let $m(\pi)=|\supp(\pi)|$ denote the number of moved vertices.

We use the Cayley graph and transposition generating graph notation introduced in the abstract.

For the complete multipartite graph $\Gamma=K_{a_1,\ldots,a_k}$, where $k\geq2$, $a_i\geq1$, and $n=\sum_{i=1}^k a_i$, the vertex set is partitioned into independent sets $V_1,\ldots,V_k$, with $|V_i|=a_i$. Its edge set is
\[
E(\Gamma)=\{\{u,v\}:u\in V_i,\ v\in V_j,\ i\ne j\}.
\]
The transposition generating set associated with $\Gamma$ is
\[
S_\Gamma=\{(uv):\{u,v\}\in E(\Gamma)\}.
\]
Thus only transpositions with both endpoints in the same part are forbidden. Each transposition is its own inverse, so $S_\Gamma=S_\Gamma^{-1}$ and $\mathbf 1\notin S_\Gamma$, where $\mathbf 1$ denotes the identity permutation. By construction, $T(S_\Gamma)=\Gamma$. The transpositions corresponding to the edges of a connected graph generate the full symmetric group: it is enough to take the edges of a spanning tree. Since $\Gamma$ is connected, $S_\Gamma$ generates $\mathfrak{S}_n$.

Based on the vertex partition $V_1\cup\cdots\cup V_k$, we define the following counting functions for the nontrivial cycles of $\pi\in\mathfrak{S}_n$:
\begin{align*}
b_i(\pi)&=\#\{\text{nontrivial cycles }Q\text{ of }\pi:\supp(Q)\subseteq V_i\},\\
b(\pi)&=\sum_{i=1}^k b_i(\pi),\\
b_{\max}(\pi)&=\max_{1\leq i\leq k} b_i(\pi).
\end{align*}

A nontrivial cycle $Q$ is called a \textbf{bad cycle} if its support $\supp(Q)$ is entirely contained in some partite set $V_i$; otherwise, it is called a \textbf{good cycle}. Let $g(\pi)$ denote the number of good cycles. Define
\[
h(\pi)=\max\{b(\pi)\bmod 2,\ 2b_{\max}(\pi)-b(\pi)\}.
\]
In particular, $h(\pi)=0$ whenever $b(\pi)=0$.

Let $\ell_\Gamma(\pi)$ denote the minimum number of admissible transpositions needed to express $\pi$ as a product of elements of $S_\Gamma$. The empty product represents $\mathbf 1$. Since every generator is its own inverse, reversing a shortest expression gives a shortest sequence of right multiplications carrying $\pi$ to $\mathbf 1$. Thus $\ell_\Gamma(\pi)=\ell_\Gamma(\pi^{-1})$. If $\pi(u)$ is the label of the token at vertex $u$, exchanging tokens at adjacent vertices $u,v$ changes the configuration from $\pi$ to $\pi(uv)$, which explains the equivalence between the word length and the optimal token-swapping distance to the identity.

Left multiplication by any group element is an automorphism of the Cayley graph. Consequently, the distance between $\sigma,\tau\in\mathfrak{S}_n$ is $\ell_\Gamma(\sigma^{-1}\tau)$, and by vertex-transitivity the diameter is
\[
\diam\bigl(\Cay(\mathfrak{S}_n,S_\Gamma)\bigr)=\max_{\pi\in\mathfrak{S}_n}\ell_\Gamma(\pi).
\]
For the identity permutation, $c(\mathbf 1)=n$, $m(\mathbf 1)=g(\mathbf 1)=0$, $b_i(\mathbf 1)=0$ for every $i$, and $h(\mathbf 1)=0$.

To determine the additional cost of bad cycles, we pair them subject to the condition that the two members of each pair belong to distinct parts. The following lemma identifies the minimum number of bad cycles that must remain unpaired.

\begin{lemma}[Maximum cross-part pairing]\label{lem:pair}
For a permutation $\pi$, consider its bad cycles, with $b_i(\pi)$ of them supported in $V_i$. A pairing is admissible if each pair consists of two bad cycles from different parts and each bad cycle belongs to at most one pair. The minimum possible number of unpaired bad cycles is
\[
h(\pi)=\max\{b(\pi)\bmod 2,\ 2b_{\max}(\pi)-b(\pi)\}.
\]
Equivalently, the maximum number of pairs is
\[
\min\{\lfloor b(\pi)/2\rfloor,b(\pi)-b_{\max}(\pi)\}.
\]
\end{lemma}
\begin{proof}
Each pair contains at most one bad cycle from a given part. Consequently, at least $2b_{\max}(\pi)-b(\pi)$ bad cycles from a largest part remain unpaired. Parity also requires at least $b(\pi)\bmod2$ unpaired bad cycles.

For the converse, concatenate the bad cycles part by part into a list of $b(\pi)$ cycles, so the cycles from each part occupy a contiguous block. Put
\[
d=\max\{\lceil b(\pi)/2\rceil,b_{\max}(\pi)\}.
\]
For $1\leq i\leq b(\pi)-d$, pair the cycles in positions $i$ and $i+d$. These pairs are disjoint because $b(\pi)-d\leq d$. The two cycles in each pair belong to different parts: every part occupies a block of length at most $d$, so no block contains two positions whose difference is $d$. The construction gives
\[
b(\pi)-d=\min\{\lfloor b(\pi)/2\rfloor,b(\pi)-b_{\max}(\pi)\}
\]
pairs and leaves $2d-b(\pi)=h(\pi)$ cycles unpaired. This attains both lower bounds and proves the formula, including the case $b(\pi)=0$. Since the pairing has maximum cardinality, any two unpaired cycles must lie in the same part; otherwise they could be paired.
\end{proof}

\section{The exact word-length formula}\label{sec:word}
The pairing lemma determines the number of bad cycles left unpaired. We now state the main result and establish the auxiliary lemmas needed for its proof.

\begin{theorem}[Exact word length]\label{thm:distance}
For every $\pi\in\mathfrak{S}_n$, the word length with respect to $S_\Gamma$ is
\begin{equation}\label{eq:distance}
\ell_\Gamma(\pi)=n-c(\pi)+b(\pi)+h(\pi).
\end{equation}
Equivalently,
\begin{equation}\label{eq:distance-m}
\ell_\Gamma(\pi)=m(\pi)-g(\pi)+h(\pi).
\end{equation}
\end{theorem}

\begin{remark}[Relation to cographs]\label{rem:cographs}
Complete multipartite graphs are cographs, so \eqref{eq:distance} can also be obtained from Theorem~4.13 of Tonetti, dos Santos, and Urrutia~\cite{Tonetti2024}. In the cotree of $K_{a_1,\ldots,a_k}$, the bad cycles are exactly the zero-cycles, and the good cycles together with the fixed points are the one-cycles; the cycle matching graph $H$ built on the $b(\pi)$ zero-cycles is the complete multipartite graph $K_{b_1(\pi),\ldots,b_k(\pi)}$, whose maximum matching has size $\min\{\lfloor b(\pi)/2\rfloor,b(\pi)-b_{\max}(\pi)\}$; substituting this value into their formula yields \eqref{eq:distance}. We keep the self-contained proof because it isolates the closed form $h(\pi)=\max\{b(\pi)\bmod 2,\ 2b_{\max}(\pi)-b(\pi)\}$, the term to be maximized in Section~\ref{sec:diameter}, and because it underlies the $O(n)$-time algorithm of Section~\ref{sec:algorithm}.
\end{remark}

To prove Theorem~\ref{thm:distance}, we first describe the effect of a transposition on the cycle decomposition, then determine the optimal costs of reducing good cycles, paired bad cycles, and unpaired bad cycles.

\begin{lemma}[Effect of right multiplication by a transposition]\label{lem:merge}
Let $u,v$ be distinct vertices. If $u,v$ belong to the same cycle of $\pi$, right multiplication by $(uv)$ splits that cycle into two cycles. If they belong to different cycles, it merges them into a single cycle. All other cycles remain unchanged.
\end{lemma}
\begin{proof}
If the two vertices lie in the same cycle, write it in cyclic order as $(u\ x_1\ \cdots\ x_i\ v\ y_1\ \cdots\ y_j)$. Right multiplication by $(uv)$ changes the images of $u$ and $v$ and leaves all other images unchanged. The two resulting cycles are $(u\ y_1\ \cdots\ y_j)$ and $(v\ x_1\ \cdots\ x_i)$, with an empty list interpreted as a fixed point. If the vertices lie in different cycles, write these as $(u\ x_1\ \cdots\ x_i)$ and $(v\ y_1\ \cdots\ y_j)$. After multiplication the new cycle is $(u\ y_1\ \cdots\ y_j\ v\ x_1\ \cdots\ x_i)$. This proves both assertions, including the case of fixed points.
\end{proof}

\begin{lemma}[Good-cycle reduction]\label{lem:good}
Every good cycle $\sigma$ of length $s\geq2$ can be transformed into fixed points using exactly $s-1$ allowed transpositions, without changing any other cycle. This is the minimum cost even if other vertices may be used temporarily and are restored at the end.
\end{lemma}
\begin{proof}
The assertion is immediate for $s=2$, since the two vertices then belong to different parts. Suppose $s\geq3$. We claim that there is a vertex $v$ of $\sigma$ whose predecessor $w$ in the cyclic order belongs to a different part and such that deleting $v$ leaves a good cycle.

If some part occurs at least twice on $\sigma$ but not at every position, choose a vertex $v$ in that part immediately following a vertex $w$ from another part. Deleting $v$ leaves at least one vertex in each of these two parts. If every part represented on $\sigma$ occurs exactly once, then $s\geq3$ and deleting any vertex leaves at least two parts represented. Thus the required pair $w,v$ exists.

Write $\sigma=(w\ v\ x_3\ \cdots\ x_s)$. The transposition $(wv)$ is allowed, and under our product convention
\[
\sigma(wv)=(w\ x_3\ \cdots\ x_s),
\]
where $v$ is now fixed and the displayed nontrivial cycle is good and has length $s-1$. By induction, this shorter cycle can be sorted in $s-2$ transpositions. Applying $(wv)$ first and then those $s-2$ transpositions sorts $\sigma$ in $s-1$ transpositions. No shorter sequence is possible: the cycle count must increase by $s-1$, and each transposition increases the cycle count by at most one.
\end{proof}

\begin{lemma}[Bad-cycle reduction]\label{lem:bad}
Let $\tau$ and $\rho$ be disjoint bad cycles. In each assertion, the specified nontrivial cycles are reduced to fixed points while the final image of every other vertex equals its initial image. The minimum costs are taken over all admissible sequences with this property, including sequences that temporarily use other vertices.
\begin{enumerate}[label=(\alph*)]
\item If $\tau$ and $\rho$ lie in different parts, the product $\tau\rho$ can be sorted in exactly $|\tau|+|\rho|$ allowed transpositions.
\item If $x$ is a fixed vertex outside the part containing $\tau$, then $\tau$ together with $x$ can be sorted in exactly $|\tau|+1$ allowed transpositions, with $x$ fixed again at the end.
\end{enumerate}
\end{lemma}
\begin{proof}
For (a), choose $u\in\supp(\tau)$ and $v\in\supp(\rho)$. The transposition $(uv)$ is allowed, and $\tau\rho(uv)$ is a single good cycle on the $|\tau|+|\rho|$ vertices of $\supp(\tau)\cup\supp(\rho)$. Apply $(uv)$ first and then use Lemma~\ref{lem:good} to sort this good cycle. The construction uses $1+(|\tau|+|\rho|-1)=|\tau|+|\rho|$ transpositions. For the lower bound, consider any reduction sequence, and let $e$ and $\mu$ denote the numbers of cycle-splitting and cycle-merging steps. The total cycle count increases by $|\tau|+|\rho|-2$, so $e-\mu=|\tau|+|\rho|-2$. Before either original bad cycle can be split, it must first be merged with another current cycle; in particular, at least one merge is necessary. Thus $\mu\geq1$, and the sequence length satisfies
\[
e+\mu=(|\tau|+|\rho|-2)+2\mu\geq |\tau|+|\rho|.
\]

For (b), choose $u\in\supp(\tau)$. The transposition $(ux)$ is allowed, and $\tau(ux)$ is a good cycle of length $|\tau|+1$. Apply $(ux)$ first and then sort $\tau(ux)$ using Lemma~\ref{lem:good}. The auxiliary vertex $x$ is fixed at the end, and the construction uses $1+|\tau|=|\tau|+1$ transpositions. For the lower bound, the cycle $\tau$ is replaced by $|\tau|$ fixed points, while the final images of all other vertices are restored. Thus the total cycle count increases by $|\tau|-1$. Hence $e-\mu=|\tau|-1$. The bad cycle $\tau$ cannot be split until it has first been merged with another current cycle, so $\mu\geq1$. Therefore
\[
e+\mu=(|\tau|-1)+2\mu\geq |\tau|+1.
\]
Both constructions are therefore optimal.
\end{proof}

\begin{proof}[Proof of Theorem~\ref{thm:distance}]
Of the $n$ vertices, exactly $m(\pi)$ are moved, so $n-m(\pi)$ are fixed points. Every nontrivial cycle is either good or bad. Thus the disjoint-cycle decomposition consists of $n-m(\pi)$ fixed points, $g(\pi)$ good cycles and $b(\pi)$ bad cycles, giving
\[
c(\pi)=(n-m(\pi))+g(\pi)+b(\pi).
\]
Rearranging yields
\begin{equation}\label{eq:cycle-decomp}
n-c(\pi)=m(\pi)-g(\pi)-b(\pi).
\end{equation}
Adding $b(\pi)+h(\pi)$ to both sides shows that the right-hand sides of \eqref{eq:distance} and \eqref{eq:distance-m} agree. We now establish matching upper and lower bounds.

\emph{Upper bound.} Choose a maximum-cardinality pairing of the bad cycles of $\pi$, with the two members of every pair belonging to different parts. By Lemma~\ref{lem:pair}, exactly $h(\pi)$ bad cycles remain unpaired. Sort every good cycle using Lemma~\ref{lem:good}, and sort each pair of bad cycles using part (a) of Lemma~\ref{lem:bad}.

If any bad cycles remain unpaired, they all lie in one part, since otherwise two of them could still be paired. After the good cycles and paired bad cycles have been sorted, every vertex outside that part is fixed. Since $k\geq2$ and every part is nonempty, choose a vertex in another part and use it as the auxiliary vertex for each unpaired bad cycle. It is restored after each operation.

Here $Q$ and $R$ denote nontrivial cycles of $\pi$, and $|Q|$ and $|R|$ are their lengths. The three sums run, respectively, over good cycles, unordered cross-part pairs of bad cycles, and unpaired bad cycles; by Lemma~\ref{lem:pair}, there are exactly $h(\pi)$ unpaired cycles. Summing the costs gives
\[
\begin{aligned}
\ell_\Gamma(\pi)\leq{}&
\sum_{Q\text{ good}}(|Q|-1)
+\sum_{\{Q,R\}\text{ paired}}(|Q|+|R|)\\
&+\sum_{Q\text{ unpaired}}(|Q|+1)
=m(\pi)-g(\pi)+h(\pi).
\end{aligned}
\]
Indeed, the cycle-length terms sum to $m(\pi)$; the good cycles contribute $-g(\pi)$, and the unpaired bad cycles contribute $h(\pi)$.
By \eqref{eq:cycle-decomp},
\[
\ell_\Gamma(\pi)\leq n-c(\pi)+b(\pi)+h(\pi).
\]

\emph{Lower bound.} Consider an arbitrary sequence of allowed transpositions that transforms $\pi$ into the identity. By Lemma~\ref{lem:merge}, a transposition either splits one current cycle into two or merges two current cycles. Let $e$ and $\mu$ be the numbers of splitting and merging steps, respectively, and let $s=e+\mu$ be the sequence length. Since the cycle count increases from $c(\pi)$ to $n$,
\begin{equation}\label{eq:split-merge}
e-\mu=n-c(\pi),\qquad s=n-c(\pi)+2\mu.
\end{equation}

Consider an original bad cycle $\tau$ supported in a part $V_i$. Take the first transposition in the reduction sequence whose endpoints include a vertex in $\supp(\tau)$. Such a transposition must occur: otherwise the restriction of the permutation to $\supp(\tau)$ never changes and the final permutation cannot be the identity. Before this first transposition, $\tau$ remains unchanged. The other endpoint must lie outside $V_i$, and hence outside $\supp(\tau)$. It therefore belongs to a different current cycle. By Lemma~\ref{lem:merge}, this transposition merges the two cycles. We call this step the first-merge event of the original bad cycle $\tau$.

A merging step can be the first-merge event for at most two original bad cycles, because it merges exactly two current cycles. If it is the first-merge event for two bad cycles, those cycles lie in different parts: immediately before this event, each of the two current cycles is still the corresponding original bad cycle, so the transposition joining them has endpoints in different parts. Consequently, the first-merge events cover the $b(\pi)$ bad cycles with singletons and pairs whose members lie in different parts. Lemma~\ref{lem:pair} implies that at least
\[
\mu\geq b(\pi)-\min\left\{\left\lfloor\frac{b(\pi)}2\right\rfloor,\ b(\pi)-b_{\max}(\pi)\right\}
=\frac{b(\pi)+h(\pi)}2
\]
merging steps are required. Substituting this bound on $\mu$ into \eqref{eq:split-merge} gives
\[
s\geq n-c(\pi)+b(\pi)+h(\pi).
\]
This holds for every reduction sequence. The upper and lower bounds coincide, proving \eqref{eq:distance} and its equivalent form \eqref{eq:distance-m}.
\end{proof}

\section{A linear-time algorithm for constructing a shortest generator sequence}\label{sec:algorithm}
The proof of the upper bound in Theorem~\ref{thm:distance} is constructive and yields a shortest sequence carrying $\pi$ to $\mathbf 1$. We now show how to implement the construction in linear time, given the image array of $\pi$ and the part label (an integer in $[k]$) of each vertex. We use the usual word-RAM model with constant-time array access and arithmetic on vertex indices. The generating graph need not be given as an explicit edge list.

All workspace arrays are allocated once for the entire input. In particular, we use reusable arrays for the circular-list links, live flags, part counts, a list of parts touched by the current call, the candidate queue, and the output sequence. A call to $\operatorname{GoodSort}$ resets only its queue indices and the entries associated with vertices and parts in its input cycle; it never clears an array of size $n$ or $k$ from scratch. The queue has capacity $2n$, and the output array has capacity $\lfloor 3n/2\rfloor$.

For a good cycle $\sigma$, call a vertex $v$ eligible if its predecessor $w$ is in a different part and the part containing $v$ occurs at least twice in the current cycle. Deleting an eligible $v$ by right multiplication by $(wv)$ leaves a good cycle. By the proof of Lemma~\ref{lem:good}, if the cycle has more than two vertices and some part is repeated, an eligible vertex exists. If no part is repeated, any vertex can be deleted as long as the cycle has more than two vertices.

Store the current cycle as a circular doubly linked list, with its length and a pointer to a surviving vertex. Maintain part counts and a queue of candidate vertices. At the beginning of a call, reset the queue's head and tail indices, initialize the links and live flags for the vertices of $\sigma$, and reset the counters of the parts represented in $\sigma$, recording which parts these are. A scan of the cycle computes these part counts, and a second scan inserts all initially eligible vertices into the queue. On deleting a vertex $v$, only the predecessor of its successor can change among surviving vertices; part counts can only decrease. Thus only the successor can become newly eligible. Insert it into the queue if it is eligible. A queued vertex that has already been deleted or is no longer eligible is discarded when examined. The queue may contain duplicate entries. If no valid entry remains and the cycle has length greater than two, all its part labels are distinct. Algorithm~\ref{alg:goodsort}, which we denote by $\operatorname{GoodSort}(\sigma)$, uses this invariant to avoid rescanning the cycle.

\begin{algorithm}[!htbp]
\caption{\texorpdfstring{$\operatorname{GoodSort}(\sigma)$}{GoodSort(sigma)}: Linear-time reduction of a good cycle}
\label{alg:goodsort}
\small
\begin{algorithmic}[1]
\Require A good cycle $\sigma$ and the part labels of its vertices
\Ensure A sequence of $|\sigma|-1$ admissible transpositions sorting $\sigma$
\State Reset the head and tail indices of the reusable candidate queue
\State Initialize the circular links and live flags for vertices of $\sigma$
\State Reset the counters of the distinct parts represented in $\sigma$, recording those parts
\State Scan $\sigma$ to compute the part counts
\State Scan $\sigma$ and enqueue every initially eligible vertex
\State Initialize the current length, surviving pointer and an empty output list
\While{the current length is greater than $2$}
    \While{the queue is nonempty and its first entry is deleted or no longer eligible}
        \State Discard the first entry
    \EndWhile
    \If{the queue is nonempty}
        \State Remove its first entry $v$
    \Else
        \State Take $v$ to be the vertex at the surviving pointer
    \EndIf
    \State Let $w$ and $u$ be the predecessor and successor of $v$, respectively
    \State Append $(wv)$; delete $v$ and mark it as no longer live
    \State Update the links, decrement the count of the part containing $v$, and decrease the current length
    \If{the surviving pointer equals $v$}
        \State Set the surviving pointer to $u$
    \EndIf
    \If{$u$ is eligible}
        \State Insert $u$ at the end of the queue
    \EndIf
\EndWhile
\State Let $u$ be the vertex at the surviving pointer and $v$ its successor; append $(uv)$
\State Clear live flags for vertices of the input cycle and reset the counters of its touched parts
\State Reset the queue head and tail indices
\State \Return the output list
\end{algorithmic}
\end{algorithm}

To pair the bad cycles, group them by part and concatenate the groups in part order, as in Lemma~\ref{lem:pair}. Put $d=\max\{\lceil b(\pi)/2\rceil,b_{\max}(\pi)\}$. Pair positions $i$ and $i+d$ for $1\leq i\leq b(\pi)-d$; the unpaired positions are $b(\pi)-d+1,\ldots,d$. This yields $b(\pi)-d$ pairs and requires neither a heap nor a sorting step. A maximum pairing leaves unpaired cycles in at most one part. After all good cycles and paired bad cycles have been reduced, every vertex outside that part is fixed. Since $k\geq2$ and all parts are nonempty, a vertex in another part is available; it can be chosen once and reused for every remaining bad cycle, because each use restores it to a fixed point.

Algorithm~\ref{alg:optimal} combines this pairing with Algorithm~\ref{alg:goodsort}. For a pair of bad cycles $\tau=(u\ x_2\ \cdots\ x_{|\tau|})$ and $\rho=(v\ y_2\ \cdots\ y_{|\rho|})$, their merged cycle after $(uv)$ is $(u\ y_2\ \cdots\ y_{|\rho|}\ v\ x_2\ \cdots\ x_{|\tau|})$. For an unpaired $\tau$ and a fixed external vertex $x$, the merged cycle after $(ux)$ is $(u\ x\ x_2\ \cdots\ x_{|\tau|})$. In either case the merged list can be constructed in time linear in its length without multiplying full permutations.

\begin{algorithm}[!htbp]
\caption{A shortest generator sequence in linear time}
\label{alg:optimal}
\small
\begin{algorithmic}[1]
\Require A permutation $\pi\in\mathfrak S_n$ and the part labels of all vertices
\Ensure A shortest sequence of admissible transpositions carrying $\pi$ to $\mathbf 1$
\State Allocate the reusable workspace arrays and output array once
\State Decompose $\pi$ into nontrivial cycles and classify them as good or bad
\State Group the bad cycles by part and concatenate the groups in part order
\State $d\gets\max\{\lceil b(\pi)/2\rceil,b_{\max}(\pi)\}$, computed from the original permutation $\pi$
\State Initialize an empty ordered output list
\For{each good cycle $Q$}
    \State Append $\operatorname{GoodSort}(Q)$ (Algorithm~\ref{alg:goodsort})
\EndFor
\For{$i=1,\ldots,b(\pi)-d$}
    \State Let $\tau,\rho$ be the bad cycles in positions $i,i+d$
    \State Choose $u\in\supp(\tau)$ and $v\in\supp(\rho)$
    \State Append $(uv)$, then $\operatorname{GoodSort}(\tau\rho(uv))$
\EndFor
\If{$b(\pi)-d<d$}
    \State Choose $x$ in a different part; all vertices outside the common part are fixed
    \For{$i=b(\pi)-d+1,\ldots,d$}
        \State Let $\tau$ be the bad cycle in position $i$; choose $u\in\supp(\tau)$
        \State Append $(ux)$, then $\operatorname{GoodSort}(\tau(ux))$
    \EndFor
\EndIf
\State \Return the output list
\end{algorithmic}
\end{algorithm}
\FloatBarrier

Reversing the output list of Algorithm~\ref{alg:optimal} gives a shortest word for $\pi$. For vertices $\sigma,\tau$ of the Cayley graph, apply the algorithm to $\sigma^{-1}\tau$ and reverse its output to obtain a shortest path from $\sigma$ to $\tau$.

\begin{theorem}[Linear-time shortest-word construction]\label{thm:linear}
Given the image array of $\pi\in\mathfrak S_n$ and the part labels of $K_{a_1,\ldots,a_k}$, the word length $\ell_\Gamma(\pi)$ and a shortest generator sequence can both be computed in $O(n)$ time and $O(n)$ space. The sequence has length at most $\lfloor3n/2\rfloor$. In the worst case, constructing an explicit shortest sequence requires $\Omega(n)$ time.
\end{theorem}
\begin{proof}
The cycle decomposition is obtained by marking visited vertices and following the permutation. Classification and computation of $c(\pi)$ and $b_i(\pi)$ use one scan of the cycles, and computation of $b(\pi)$, $b_{\max}(\pi)$ and $h(\pi)$ takes $O(k)$ time. As $k\leq n$, the word length is evaluated in $O(n)$ time by \eqref{eq:distance}. Grouping bad cycles takes $O(k+b(\pi))$ time: store one reference to each bad cycle in a list for its part (using head and tail indices and preallocated storage), then traverse the $k$ lists in part order to fill an array of $b(\pi)$ references. The cycles themselves need not be copied. With $d$ as in Algorithm~\ref{alg:optimal}, the index intervals $[1,b(\pi)-d]$ and $[d+1,b(\pi)]$ are disjoint. Each pair joins positions differing by $d$, whereas a single part occupies a contiguous block of length at most $b_{\max}(\pi)\leq d$. Thus the two cycles of each pair belong to different parts. The $b(\pi)-d$ pairs attain the maximum of Lemma~\ref{lem:pair}. The remaining indices are exactly $b(\pi)-d+1,\ldots,d$; if two remaining cycles belonged to different parts, one further pair could be added, contradicting maximal cardinality. This proves both the correctness and the linear implementation cost of the pairing, even when $b(\pi)=0$.

We now prove the queue invariant in Algorithm~\ref{alg:goodsort}: every currently eligible vertex has an unexamined entry in the queue. Initially all eligible vertices are inserted. On deleting $v$, a surviving vertex other than its successor $u$ has the same predecessor as before; a decreased part count cannot make a previously ineligible vertex eligible. The only possible new eligible vertex is $u$, which is inserted whenever it is eligible. Invalid entries are removed only from the front of the queue and tested against the current list and counts. Discarding such an entry loses no currently eligible vertex. A removed valid entry is followed immediately by deletion of its vertex; any duplicate entries for that vertex then become invalid. The invariant follows by induction. A good cycle of length at least three with a repeated part has an eligible vertex by Lemma~\ref{lem:good}; consequently, if the queue is empty after all invalid entries have been discarded, then all remaining parts are distinct. In that case the choice of the vertex at the surviving pointer is valid. Every deletion preserves a good cycle as long as more than two vertices remain, and the final two vertices belong to different parts. Therefore each call on a good cycle of length $s$ outputs exactly $s-1$ admissible transpositions and sorts that cycle.

Allocate the vertex-indexed arrays, the $k$ part counters, the touched-part list, the queue storage and the output array once for the entire algorithm. At a call on a cycle of length $s$, initialize only the links and live flags of its vertices and reset only the counters of the distinct parts represented in that cycle; record those parts so that they can be cleared at the end of the call. A constant number of scans of the cycle suffices to build the links, count the part occurrences and initialize the candidate queue. The queue is reset by changing its head and tail indices, not by clearing its storage. A surviving pointer is changed to the successor only when its vertex is deleted. Each deletion uses constant work for the list, the count and the pointer, and appends at most one new queue entry. There are at most $s$ initial entries and at most $s-2$ later entries. Each entry is removed at most once; each test at the front either removes an invalid entry or selects a vertex for deletion. The number of such tests is therefore $O(s)$, even with stale or duplicate entries. Eligibility tests and queue insertion and removal take constant time, using array operations and head and tail indices. Thus all queue operations take $O(s)$ time. At the end of a call, clear only the part counters and live-vertex flags touched by that call. Initializing the entries and appending the output take $O(s)$ time without copying an array of size $n$ or $k$ at each call. A reusable queue of capacity $2n$ suffices since every merged cycle contains distinct vertices. This establishes an $O(s)$ time bound for each call, with shared $O(n)$ workspace.

The sum of the initial lengths of all good-cycle calls, including the calls on merged cycles, is $m(\pi)+h(\pi)$. Every moved vertex occurs once in these lists, and each unpaired bad cycle requires one additional occurrence of an auxiliary vertex. The merged lists can be formed within the same bound. Each local output list may be appended to the global output exactly once, or written directly to it; neither approach copies the accumulated global output. Since $h(\pi)\leq b(\pi)\leq m(\pi)/2$, the total is at most $3n/2$. A suitable auxiliary vertex is found once by scanning the part labels, and is fixed again after each unpaired-cycle reduction. Preallocating an output array of capacity $\lfloor3n/2\rfloor$ permits constant-time appends. All stages therefore take $O(n)$ time and $O(n)$ space, including the output.

By Lemmas~\ref{lem:good} and~\ref{lem:bad}, the resulting sequence reduces the permutation to the identity, and the number of transpositions is $m(\pi)-g(\pi)+h(\pi)=\ell_\Gamma(\pi)$ by Theorem~\ref{thm:distance}. Finally, an $n$-cycle always requires at least $n-1$ transpositions because the cycle count increases by $n-1$. Writing an explicit sequence for this input requires $\Omega(n)$ output operations. Hence the linear time bound is worst-case optimal in the stated model.
\end{proof}

\section{The diameter and classical special cases}\label{sec:diameter}
\subsection{The diameter for arbitrary part sizes}
Theorem~\ref{thm:distance} determines the distance from the identity to every permutation. To obtain the diameter, it remains to maximize this word length. Put $\mathbf a=(a_1,\ldots,a_k)$, $A=\max_{1\leq i\leq k}a_i$, and
\[
\varepsilon(\mathbf a)=\begin{cases}
1,&\text{if $k$ is odd and $a_i\in\{2,3\}$ for every $i$,}\\
0,&\text{otherwise.}
\end{cases}
\]
\begin{theorem}[Exact diameter]\label{thm:diameter}
Let $\Gamma=K_{a_1,\ldots,a_k}$, where $k\geq2$, $a_i\geq1$ and $n=\sum_{i=1}^k a_i$. Then
\begin{equation}\label{eq:diameter}
\diam\bigl(\Cay(\mathfrak{S}_n,S_\Gamma)\bigr)
=n-1+\left\lfloor\frac A2\right\rfloor+\varepsilon(\mathbf a).
\end{equation}
\end{theorem}
\begin{proof}
Each bad cycle contained in $V_i$ has length at least two, and distinct cycles of $\pi$ have disjoint supports. Since $|V_i|=a_i$, we have $2b_i(\pi)\leq a_i$, and therefore
\[
b_i(\pi)\leq\left\lfloor\frac{a_i}{2}\right\rfloor.
\]
Taking the maximum over the parts gives $b_{\max}(\pi)\leq\lfloor A/2\rfloor$. We use the equivalent word-length formula \eqref{eq:distance-m}.
Moreover, $h(\pi)\leq b_{\max}(\pi)$: if $b(\pi)=0$, both sides are zero; otherwise $b(\pi)\bmod2\leq1\leq b_{\max}(\pi)$, and $2b_{\max}(\pi)-b(\pi)\leq b_{\max}(\pi)$. Thus $h(\pi)\leq\lfloor A/2\rfloor$.

\emph{Upper bound.} If $A=1$, every part is a singleton, $\Gamma=K_n$, and $b(\pi)=h(\pi)=0$. Since $c(\pi)\geq1$, the word length is at most $n-1$, as required. Assume henceforth that $A\geq2$.

\textbf{Case 1.} $m(\pi)<n$ or $g(\pi)\geq1$. In the former case $m(\pi)\leq n-1$, and in the latter $m(\pi)-g(\pi)\leq n-1$. Hence in either case
\[
\ell_\Gamma(\pi)\leq n-1+\left\lfloor\frac A2\right\rfloor.
\]

\textbf{Case 2.} $m(\pi)=n$ and $g(\pi)=0$. There is no fixed point, and every cycle is contained in a single part. Therefore $a_i\geq2$ and $b_i(\pi)\geq1$ for each $i$. In particular,
\[
\begin{gathered}
b(\pi)\geq b_{\max}(\pi)+k-1,\\
\qquad 2b_{\max}(\pi)-b(\pi)\leq\left\lfloor\frac A2\right\rfloor-k+1\leq\left\lfloor\frac A2\right\rfloor-1.
\end{gathered}
\]
If $A\geq4$, the parity term satisfies $b(\pi)\bmod 2\leq1\leq\lfloor A/2\rfloor-1$. It follows that $h(\pi)\leq\lfloor A/2\rfloor-1$, and $\ell_\Gamma(\pi)\leq n-1+\lfloor A/2\rfloor$.

If $A\in\{2,3\}$, then every $a_i$ belongs to $\{2,3\}$, since in this case all parts have size at least two. A part of size two or three that is covered by nontrivial cycles must contain exactly one such cycle, so $b_i(\pi)=1$ for every $i$. Thus $b(\pi)=k$, $b_{\max}(\pi)=1$, and
\[
h(\pi)=\max\{k\bmod2,2-k\}=k\bmod2.
\]
Since $m(\pi)=n$, the word length is $n+(k\bmod2)=n-1+\lfloor A/2\rfloor+\varepsilon(\mathbf a)$. The preceding cases prove the desired upper bound for every permutation.

\emph{Lower bound.} We construct a permutation attaining the upper bound in each case considered above. Relabel the parts, if necessary, so that $a_1=A$. If $A=1$, an $n$-cycle has $c(\pi)=1$ and word length $n-1$.

Suppose $A\geq2$. List the vertices of $V_1$ as $x_1,\ldots,x_A$. Cover $V_1$ by $\lfloor A/2\rfloor$ disjoint bad cycles: if $A$ is even, use $(x_1\ x_2)\cdots(x_{A-1}\ x_A)$; if $A$ is odd, use $(A-3)/2$ disjoint transpositions on the first $A-3$ vertices and the cycle $(x_{A-2}\ x_{A-1}\ x_A)$. Thus all $A$ vertices are moved in either case.

If $k\geq3$, put all remaining vertices, those in $V_2\cup\cdots\cup V_k$, into a single cycle. This cycle has at least two vertices from distinct parts and is good. The resulting permutation has $m(\pi)=n$, $g(\pi)=1$, $b(\pi)=b_{\max}(\pi)=\lfloor A/2\rfloor$ and $h(\pi)=\lfloor A/2\rfloor$. Its length is $n-1+\lfloor A/2\rfloor$. If $\varepsilon(\mathbf a)=0$, this attains the desired bound.

If $\varepsilon(\mathbf a)=1$, put the vertices of each $V_i$ in a single nontrivial cycle. Since each part has size two or three, this defines a permutation with $m(\pi)=n$, $g(\pi)=0$, $b(\pi)=k$, $b_{\max}(\pi)=1$, and $h(\pi)=1$ because $k$ is odd. Its word length is $n+1=n-1+\lfloor A/2\rfloor+\varepsilon(\mathbf a)$.

Finally, if $k=2$, the exceptional term is zero. When $a_2=1$, leave the vertex of $V_2$ fixed and use the $\lfloor A/2\rfloor$ bad cycles on $V_1$. Then $m(\pi)=n-1$, $g(\pi)=0$, and $h(\pi)=\lfloor A/2\rfloor$, giving length $n-1+\lfloor A/2\rfloor$. When $a_2\geq2$, put all vertices of $V_2$ in one bad cycle and retain the $\lfloor A/2\rfloor$ bad cycles of $V_1$. Here $m(\pi)=n$, $g(\pi)=0$, $b(\pi)=\lfloor A/2\rfloor+1$, and $b_{\max}(\pi)=\lfloor A/2\rfloor$. The parity of $\lfloor A/2\rfloor+1$ equals that of $\lfloor A/2\rfloor-1$, and $\lfloor A/2\rfloor-1\geq0$, so
\[
h(\pi)=\max\{(\lfloor A/2\rfloor+1)\bmod2,\lfloor A/2\rfloor-1\}=\lfloor A/2\rfloor-1.
\]
The word length is $n-1+\lfloor A/2\rfloor$. In all cases, an extremal permutation attains the upper bound, completing the proof.
\end{proof}

The preceding theorem applies to all positive part-size vectors. In particular, the following three choices yield the classical generating graphs:
\begin{itemize}
\item $k=2$ and $(a_1,a_2)=(p,q)$ give $K_{p,q}$;
\item $k=p$ and $a_1=\cdots=a_p=q$ give the balanced complete multipartite graph $K_{q,\ldots,q}$;
\item $k=p+1$ and $(a_1,\ldots,a_k)=(q,1,\ldots,1)$ give $K_p\vee\overline{K_q}$ for $q\geq1$.
\end{itemize}
The special cases are not disjoint graph classes. For example, the balanced bipartite graph occurs when $p=2$, and a complete split graph with a single clique vertex is a star if $q\geq1$. Although Theorem~\ref{thm:diameter} immediately implies their diameter values, we give direct proofs from the word-length formula. These proofs reveal how the pairing term specializes to the particular part structure and identify permutations that realize the diameter.

\subsection{Complete bipartite graphs \texorpdfstring{$K_{p,q}$}{K(p,q)}}
Let $\Gamma=K_{p,q}$, with independent parts $V_1$ and $V_2$ of sizes $p$ and $q$, respectively. Every bad cycle lies in one of these two parts. Thus the only possible pairs are those consisting of one bad cycle from each part. The maximum number of pairs is $\min\{b_1(\pi),b_2(\pi)\}$, and the remaining number is
\[
h(\pi)=|b_1(\pi)-b_2(\pi)|.
\]
In particular, Theorem~\ref{thm:distance} gives the specialized word-length formula
\begin{equation}\label{eq:bip-word}
\begin{aligned}
\ell_\Gamma(\pi)&=n-c(\pi)+2\max\{b_1(\pi),b_2(\pi)\}\\
&=m(\pi)-g(\pi)+|b_1(\pi)-b_2(\pi)|,
\end{aligned}
\end{equation}
where $n=p+q$. Maximizing this expression yields the following corollary.
\begin{corollary}[Complete bipartite graphs]\label{cor:bip}
For $p,q\geq1$,
\[
\diam\bigl(\Cay(\mathfrak{S}_{p+q},S_{K_{p,q}})\bigr)
=p+q-1+\left\lfloor\frac{\max\{p,q\}}2\right\rfloor.
\]
\end{corollary}
\begin{proof}
By interchanging the two parts if necessary, assume $p\geq q$. If $p=q=1$, the generating graph has one edge, and the two vertices of the Cayley graph are adjacent, so the formula gives $1$.

For $p\geq2$, both $b_1(\pi)$ and $b_2(\pi)$ are at most $\lfloor p/2\rfloor$. If $m(\pi)-g(\pi)\leq n-1$, then \eqref{eq:bip-word} immediately gives the upper bound $n-1+\lfloor p/2\rfloor$. Otherwise both parts are fully covered by bad cycles, so $b_1(\pi),b_2(\pi)\geq1$ and $|b_1(\pi)-b_2(\pi)|\leq\lfloor p/2\rfloor-1$. The same upper bound follows.

For equality, cover the part $V_1$ by $\lfloor p/2\rfloor$ bad cycles, using $p/2$ transpositions if $p$ is even and $(p-3)/2$ transpositions together with one 3-cycle if $p$ is odd. If $q=1$, fix the sole vertex of $V_2$. Then $m(\pi)=n-1$, $g(\pi)=0$, $b_1(\pi)=\lfloor p/2\rfloor$, and $b_2(\pi)=0$, so equation~\eqref{eq:bip-word} gives $n-1+\lfloor p/2\rfloor$. If $q\geq2$, put all vertices of $V_2$ into one bad cycle. Then $m(\pi)=n$, $g(\pi)=0$, $b_1(\pi)=\lfloor p/2\rfloor$ and $b_2(\pi)=1$, so the length is $n+\lfloor p/2\rfloor-1$, since $p\geq2$. The upper bound is attained, proving the claim.
\end{proof}

Formula~\eqref{eq:bip-word} is the word-metric form of the complete-bipartite formula in \cite[Lemma 5]{Yamanaka2015}. For more than two parts, the term $h(\pi)$ also accounts for the parity obstruction that can leave one bad cycle unpaired even when no single part contains a majority of the bad cycles.

\subsection{Balanced complete multipartite graphs \texorpdfstring{$K_{q,\ldots,q}$}{K(q,...,q)}}
Let $\Gamma=K_{\underbrace{q,\ldots,q}_{p\text{ copies}}}$ and denote its transposition set by $S_{BM}(p,q)=S_\Gamma$. All parts have size $q$, and $n=pq$. By \eqref{eq:distance-m}, $\ell_\Gamma(\pi)=m(\pi)-g(\pi)+h(\pi)$, with $b_i(\pi)\leq\lfloor q/2\rfloor$ for every $i$.
\begin{corollary}[Balanced complete multipartite graphs]\label{cor:balanced}
Let $p\geq2$, $q\geq1$, and $n=pq$. Then
\[
\diam\bigl(\Cay(\mathfrak{S}_{pq},S_{BM}(p,q))\bigr)
=pq-1+\left\lfloor\frac q2\right\rfloor+\varepsilon_{p,q},
\]
where
\[
\varepsilon_{p,q}=\begin{cases}
1,&q\in\{2,3\}\text{ and }p\text{ is odd},\\
0,&\text{otherwise}.
\end{cases}
\]
\end{corollary}
\begin{proof}
For $q=1$, the generating graph is $K_p$ and $\ell_\Gamma(\pi)=p-c(\pi)$. Its maximum is $p-1$, attained by a $p$-cycle. For $p=2$ and $q\geq2$, the result is precisely Corollary~\ref{cor:bip}. We now assume $p\geq3$ and $q\geq2$.

As $h(\pi)\leq b_{\max}(\pi)\leq\lfloor q/2\rfloor$, the length is at most $n-1+\lfloor q/2\rfloor$ whenever $m(\pi)-g(\pi)\leq n-1$. Otherwise each part is covered by bad cycles, and $b_i(\pi)\geq1$ for every $i$. Hence
\[
2b_{\max}(\pi)-b(\pi)\leq b_{\max}(\pi)-(p-1)\leq \lfloor q/2\rfloor-p+1.
\]
For $q\geq4$ we have $\lfloor q/2\rfloor\geq2$ and $h(\pi)\leq\max\{1,\lfloor q/2\rfloor-p+1\}\leq \lfloor q/2\rfloor-1$. Consequently the length is at most $n+\lfloor q/2\rfloor-1$. For $q\in\{2,3\}$, each part must contain exactly one bad cycle, and hence $b(\pi)=p$, $b_{\max}(\pi)=1$ and $h(\pi)=p\bmod2$. In this situation the length is $n+(p\bmod2)$. Thus for all $q\geq2$,
\[
\ell_\Gamma(\pi)\leq n-1+\lfloor q/2\rfloor+\varepsilon_{p,q}.
\]

We construct extremal permutations explicitly. If $q\geq4$, or if $q\in\{2,3\}$ and $p$ is even, cover $V_1$ by $\lfloor q/2\rfloor$ bad cycles (all transpositions if $q$ is even, and one 3-cycle together with $\lfloor q/2\rfloor-1$ transpositions otherwise). Put all vertices of $V_2\cup\cdots\cup V_p$ into a single good cycle. Then $m(\pi)=n$, $g(\pi)=1$, $b(\pi)=b_{\max}(\pi)=\lfloor q/2\rfloor$, and $h(\pi)=\lfloor q/2\rfloor$. The word length is $n-1+\lfloor q/2\rfloor$.

If $q\in\{2,3\}$ and $p$ is odd, put each part into a single bad cycle, i.e., a transposition when $q=2$ and a 3-cycle when $q=3$. This permutation moves all vertices, has no good cycles, and has $h(\pi)=1$. Its length is $n+1$, equal to $n-1+\lfloor q/2\rfloor+\varepsilon_{p,q}$ because $\lfloor q/2\rfloor=1$ and $\varepsilon_{p,q}=1$. Therefore the upper bound is attained in every case.
\end{proof}

\subsection{Complete split graphs \texorpdfstring{$K_p\vee\overline{K_q}$}{K(p) joined with an independent set of size q}}
Let $\Gamma=\CS(p,q)=K_p\vee\overline{K_q}$, where $p\geq1$ and $q\geq0$. Its clique contains $p$ vertices and its independent set contains $q$ vertices. Write $S_{\CS(p,q)}=S_\Gamma$ for the transpositions corresponding to its edges. For $q\geq1$, the graph is $K_{q,1,\ldots,1}$, with $p$ singleton parts. Only the independent part can contain a nontrivial bad cycle; we denote its bad-cycle count by $b_I(\pi)=b_1(\pi)$, where the subscript $I$ refers to the independent set. For $q=0$, the graph is complete, with singleton parts, and we set $b_I(\pi)=0$; this also covers the one-vertex case $p=1$. Thus $b(\pi)=b_{\max}(\pi)=h(\pi)=b_I(\pi)$, and the word-length formula becomes
\begin{equation}\label{eq:split-word}
\ell_\Gamma(\pi)=n-c(\pi)+2b_I(\pi)
=m(\pi)-g(\pi)+b_I(\pi),\qquad n=p+q.
\end{equation}
For the boundary case $p=1$, $q=0$, the sole permutation is the identity and both expressions in \eqref{eq:split-word} are zero (with all nontrivial-cycle counts zero). This recovers the known token-swapping formula for complete split graphs of \cite{Yasui2015}; the same complete-split optimum is used in the lower-bound argument of \cite[Lemma 4.6]{Wagner2023}. In our notation, the term added to $n-c(\pi)$ is $2b_I(\pi)$; the general formula extends these special cases via a common pairing framework for an arbitrary number of parts.
\begin{corollary}[Complete split graphs]\label{cor:split}
For $p\geq1$ and $q\geq0$,
\[
\diam\bigl(\Cay(\mathfrak{S}_{p+q},S_{\CS(p,q)})\bigr)
=p-1+\left\lfloor\frac{3q}{2}\right\rfloor.
\]
\end{corollary}
\begin{proof}
For $q=0$ the generating graph is the complete graph $K_p$. If $p=1$, the Cayley graph has one vertex and diameter zero; otherwise the maximum of $p-c(\pi)$ is $p-1$, attained by a $p$-cycle. This is the asserted formula. If $q=1$, the graph is $K_{p+1}$, and the diameter is $p$, also equal to $p-1+\lfloor3/2\rfloor$.

Suppose $q\geq2$. We have $b_I(\pi)\leq\lfloor q/2\rfloor$. If all vertices are moved, then at least one good cycle contains a clique vertex, since each clique vertex forms a singleton part. Thus $m(\pi)-g(\pi)\leq n-1$ whether or not all vertices are moved. By equation~\eqref{eq:split-word},
\[
\ell_\Gamma(\pi)\leq n-1+\left\lfloor\frac q2\right\rfloor=p-1+\left\lfloor\frac{3q}{2}\right\rfloor.
\]

For equality, cover the independent set by $\lfloor q/2\rfloor$ bad cycles, using $q/2$ transpositions if $q$ is even and $(q-3)/2$ transpositions together with a 3-cycle if $q$ is odd. If $p=1$, leave the clique vertex fixed. Then $m(\pi)=n-1$, $g(\pi)=0$, and $b_I(\pi)=\lfloor q/2\rfloor$, giving length $n-1+\lfloor q/2\rfloor$. If $p\geq2$, put the $p$ clique vertices into one good cycle (they lie in distinct singleton parts). Then $m(\pi)=n$, $g(\pi)=1$, and $b_I(\pi)=\lfloor q/2\rfloor$, also giving $n-1+\lfloor q/2\rfloor$. This attains the upper bound and proves the formula.
\end{proof}

\section{Concluding remarks}\label{sec:conclusion}
We determined the exact word length of every permutation with respect to the transpositions of a complete multipartite generating graph in explicit closed form. The formula is governed by the cycle structure and the maximum cross-part pairing of bad cycles; its maximum gives the exact Cayley-graph diameter, including the exceptional parity case. The complete bipartite, balanced complete multipartite, and complete split results follow as special cases. Our constructive algorithm outputs a shortest generator sequence in $O(n)$ time and space, which is asymptotically optimal for explicit output. A natural direction is to identify broader classes of transposition generating graphs whose forbidden transpositions admit a similarly tractable cycle-pairing structure.

\clearpage
\section*{Funding}
This work was supported by the Natural Science Foundation of Xinjiang Uygur Autonomous Region [grant number 2025D01C38] and the National Natural Science Foundation of China [grant number 12461066].

\section*{Declaration of competing interest}
The authors declare that they have no known competing financial interests or personal relationships that could have appeared to influence the work reported in this paper.

\appendix
\section{MATLAB code for BFS diameter verification}\label{app:matlab}
The following base MATLAB program computes the diameter of each tested Cayley graph
independently by breadth-first search and compares it with the formula in
Theorem~\ref{thm:diameter}. Since a Cayley graph is vertex-transitive, its
diameter equals the maximum distance from the identity; thus one BFS from the
identity suffices for each generating set. Running \texttt{verify\_bfs\_diameter}
starts the full check, and \texttt{verify\_bfs\_diameter(6)} runs a shorter check
through order 6. The program uses no additional toolbox. A total of 925,310
permutation states is processed, summed separately for each part-size type.
These finite checks supplement, but do not replace, the proof for arbitrary
part sizes.

\lstset{language=Matlab,basicstyle=\ttfamily\footnotesize,columns=fullflexible,keepspaces=true,breaklines=true,showstringspaces=false,upquote=true,numbers=left,numberstyle=\tiny,numbersep=6pt,xleftmargin=1.5em,frame=single,aboveskip=8pt,belowskip=6pt}
\begin{lstlisting}
function verify_bfs_diameter(maxN)
% VERIFY_BFS_DIAMETER
% Exhaustive BFS verification of the diameter formula for
% transposition-generated Cayley graphs of complete multipartite graphs.
%
% Usage:
%   verify_bfs_diameter       % checks all part-size types for n = 2,...,8
%   verify_bfs_diameter(6)    % shorter check for n = 2,...,6
%
% Requires base MATLAB only. No toolbox is needed.
% The program computes the Cayley-graph diameter independently by BFS
% and compares it with the formula in the Exact diameter theorem.

if nargin == 0
    maxN = 8;
end
if ~isscalar(maxN) || maxN ~= floor(maxN) || maxN < 2 || maxN > 8
    error('verify_bfs_diameter:InvalidInput', ...
        'maxN must be an integer between 2 and 8.');
end

numberOfTypes = 0;
totalStates = 0;
fprintf('Parts                 BFS diameter   Formula diameter\n');

for n = 2:maxN
    % All integer partitions of n; the one-part case is excluded.
    types = part_sizes(n,n);

    % Every row is a permutation. The identity is the first row.
    P = sortrows(perms(1:n));
    numberOfStates = size(P,1);

    % List all possible transpositions once for this order.
    E = nchoosek(1:n,2);
    numberOfTranspositions = size(E,1);

    % Precompute the endpoint of every possible transposition from
    % every permutation state. Columns corresponding to forbidden
    % within-part transpositions are omitted separately for each type.
    adjacent = zeros(numberOfStates,numberOfTranspositions);
    for j = 1:numberOfTranspositions
        u = E(j,1);
        v = E(j,2);
        Q = P;
        Q(:,[u v]) = Q(:,[v u]);
        [found,index] = ismember(Q,P,'rows');
        if ~all(found)
            error('verify_bfs_diameter:NeighbourLookup', ...
                'A transposition neighbour could not be located.');
        end
        adjacent(:,j) = index;
    end

    for j = 1:numel(types)
        a = types{j};
        k = numel(a);
        if k < 2
            continue;
        end

        % Assign consecutive vertices to the k partite sets.
        partLabel = zeros(n,1);
        first = 1;
        for i = 1:k
            last = first + a(i) - 1;
            partLabel(first:last) = i;
            first = last + 1;
        end

        % A transposition is admissible exactly when its endpoints
        % belong to different partite sets.
        allowed = partLabel(E(:,1)) ~= partLabel(E(:,2));
        if ~any(allowed)
            error('verify_bfs_diameter:NoGenerators', ...
                'The generating set is empty for parts %s.',mat2str(a));
        end

        % Breadth-first search from the identity permutation.
        distance = -ones(numberOfStates,1);
        distance(1) = 0;
        frontier = 1;
        depth = 0;
        while ~isempty(frontier)
            candidates = unique(adjacent(frontier,allowed));
            candidates = candidates(:);
            frontier = candidates(distance(candidates) == -1);
            if ~isempty(frontier)
                depth = depth + 1;
                distance(frontier) = depth;
            end
        end

        if any(distance < 0)
            error('verify_bfs_diameter:Disconnected', ...
                'BFS did not reach every permutation for parts %s.',mat2str(a));
        end

        bfsDiameter = max(distance);

        % Theoretical diameter from the Exact diameter theorem.
        A = max(a);
        epsilon = (mod(k,2) == 1) && all((a == 2) | (a == 3));
        formulaDiameter = n - 1 + floor(A/2) + double(epsilon);

        fprintf('%-21s %7d          %7d\n', ...
            mat2str(a),bfsDiameter,formulaDiameter);

        if bfsDiameter ~= formulaDiameter
            error('verify_bfs_diameter:DiameterMismatch', ...
                'BFS and formula disagree for parts %s.',mat2str(a));
        end

        numberOfTypes = numberOfTypes + 1;
        totalStates = totalStates + numberOfStates;
    end
end

fprintf('\nPASS: %d part-size types; %d permutation states\n', ...
    numberOfTypes,totalStates);
if maxN == 8
    if numberOfTypes ~= 58 || totalStates ~= 925310
        error('verify_bfs_diameter:UnexpectedTotals', ...
            'The enumeration totals are not the expected values.');
    end
end
end

function C = part_sizes(n,cap)
% Return all integer partitions of n in nonincreasing order.
if n == 0
    C = {[]};
    return;
end
C = {};
for a = min(n,cap):-1:1
    tails = part_sizes(n-a,a);
    for j = 1:numel(tails)
        C{end+1} = [a tails{j}]; %#ok<AGROW>
    end
end
end
\end{lstlisting}

\end{document}